\documentclass[runningheads,envcountsame]{llncs}
\usepackage[T1]{fontenc}
\usepackage{newtxtext}       % 
\usepackage[varvw]{newtxmath}       % selects Times Roman as basic font

\usepackage{graphicx}
\usepackage{booktabs}

\newcommand{\uv}{\ensuremath{\top}}
\newcommand{\tv}{\ensuremath{\mathbf 1}}
\newcommand{\bv}{\ensuremath{\mathbf 0}}

\renewenvironment{proof}{\noindent\emph{Proof.  }}{\hfill$\blacksquare$ \medskip}

\def\*#1{\mathbf{#1}}

\begin{document}
\title{Weak algebraizability for logics of indicative conditionals}
\author{
%Umberto Rivieccio\orcidID{0000-0003-1364-5003}\\
Miguel Muñoz Pérez\orcidID{0009-0001-3468-8208}
}
%Third Author\inst{3}\orcidID{2222--3333-4444-5555}
%\author{}
%\institute{}
\authorrunning{M. Muñoz~Pérez }
%\authorrunning{Muñoz \& Rivieccio}
\institute{Departamento de L\'ogica, Historia y Filosof\'ia de la Ciencia, UNED \\
Madrid, Spain \\
% \email{umberto@fsof.uned.es}\\
\email{mupemiguel99@gmail.com}
}

\maketitle              % typeset the header of the contribution

\begin{abstract}
    We consider weak versions of some trivalent logics of indicative conditionals, obtained by restricting atomic assignments to the classical truth-values, in the context of the formal framework recently developed by Nakov and Quadrellaro. We analyze how the original structural logics can be recovered from their weak counterparts and, additionally, study which of the three algebraizability notions available for weak logics hold for our new systems.
\end{abstract}


\section{Introduction}

In this note we wish to present some ongoing work continuing the study from the series of papers \cite{Greati23,Riv25,wollic,tableaux,yoreacts,ebl}, which have been concerned with the study of several algebraic and axiomatic features of some three-valued logics of indicative conditionals, namely, those attributed in the literature to De Finetti (see, e.g., \cite{deFin,egre20211,egre20212}), Cooper (see, e.g., \cite{Cooper1968,Riv25}), Farrell (see, e.g., \cite{Fa79,Fa86,wollic}) and Cantwell (see, e.g.,  \cite{Ca08,Mo84,Ol16}). In particular, our main aim is to analyze how several generalizations of Tarskian logics and algebraizability, introduced in \cite{nakov}, apply to the aforementioned systems.

Three-valued logics of indicative conditionals have been vindicated in \cite{egre20211,egre20212,sprenger,egreprob,egrecollapse} as a very appealing approach for studying the semantics of conditional statements, both philosophically and mathematically. The trivalent approach not only provides truth-functional truth conditions for these statements, but also seems to smoothly fit with the probabilistic considerations behind the traditional analysis assertability conditions (see, e.g., \cite{egreprob}). On the mathematical side, since these logics are defined as induced by logical matrices, the usual tools of algebraic logic can be deployed in order to settle their behavior. Define $A_3 := \{\bv, \uv, \tv\}$ and $D := \{\top, \tv\}$; the aforementioned logics are: 
\begin{itemize}
    \item[1.] \textit{De Finetti's logic} DF, the logic
    induced by the matrix $(\mathbf{DF_3}, D)$, where $\mathbf{DF_3} := (A_3; \neg, \land_\mathsf{K}, \lor_\mathsf{K}, \to_\mathsf{DF})$;
    \item[2.] The structural version of \textit{Cooper's logic of ordinary language}, the logic sOL
    induced by the matrix $(\mathbf{sOL_3}, D)$, where $\mathbf{sOL_3} := (A_3; \neg, \land_\mathsf{OL}, \lor_\mathsf{OL}, \to_\mathsf{OL})$;
    \item[3.] \textit{Farrell's logic} F, the logic induced by the matrix $(\mathbf{F_3}, D)$, where one sets $\mathbf{F_3} := (A_3; \neg, \land_\mathsf{K}, \lor_\mathsf{K}, \to_\mathsf{F})$;
    \item[4.] \textit{Cantwell's logic of conditional negation} CN, the logic 
    induced by the matrix $(\mathbf{CN_3}, D)$, where $\mathbf{CN_3} := (A_3; \neg, \land_\mathsf{K}, \lor_\mathsf{K},\to_\mathsf{OL})$; 
\end{itemize}
where the operations are defined in Fig. \ref{fig:truth-tables2}. We already know that DF fails to be protoalgebraic (and hence algebraizable) while being truth-equational (see, e.g., \cite{wollic}), that sOL is algebraizable with respect to the class of OL-algebras (see, e.g., \cite{Riv25,wollic}) and that both F and CN are algebraizable with respect to the class of, respectively, F and CN-algebras (see, e.g., \cite{wollic,ebl}).

\begin{figure}[h]
    \centering
    \begin{tabular}{@{}c|ccc@{}}
        \toprule
         $\land_\mathsf{OL}$ & \bv & \uv & \tv  \\
        \midrule
        \bv & \bv & \bv & \bv \\
         \uv & \bv  & \uv &  \tv\\
         \tv & \bv  & \tv &  \tv \\
        \bottomrule
    \end{tabular}
    \quad
    \begin{tabular}{@{}c|ccc@{}}
        \toprule
         $\lor_\mathsf{OL}$ & \bv & \uv & \tv \\
        \midrule
        \bv & \bv & \bv & \tv \\
         \uv & \bv & \uv & \tv\\
         \tv & \tv & \tv & \tv \\
        \bottomrule
    \end{tabular}
    \quad
    \begin{tabular}{@{}c|ccc@{}}
        \toprule
         $\land_\mathsf{K}$ & \bv & \uv & \tv\\
        \midrule
         \bv & \bv & \bv & \bv\\
         \uv & \bv & \uv & \uv \\
         \tv & \bv & \uv & \tv\\
        \bottomrule
    \end{tabular}
    \quad
    \begin{tabular}{@{}c|ccc@{}}
        \toprule
         $\lor_\mathsf{K}$ & \bv & \uv & \tv\\
        \midrule
         \bv & \bv & \uv & \tv\\
         \uv & \uv & \uv & \tv \\
         \tv & \tv & \tv & \tv\\
        \bottomrule
    \end{tabular}
    \\[1.2em]
    \begin{tabular}{@{}c|c@{}}
        \toprule
         & $\neg$ \\
         \midrule
         \bv & \tv\\
         \uv & \uv\\
         \tv & \bv\\
         \bottomrule
    \end{tabular}
    \quad
    \begin{tabular}{@{}c|ccc@{}}
        \toprule
         $\to_\mathsf{OL}$ & \bv & \uv & \tv \\
        \midrule
        \bv & \uv & \uv & \uv\\
         \uv & \bv & \uv & \tv\\
         \tv & \bv & \uv & \tv\\
        \bottomrule
    \end{tabular}
    \quad
    \begin{tabular}{@{}c|ccc@{}}
        \toprule
         $\to_\mathsf{DF}$ & \bv & \uv & \tv\\
        \midrule
         \bv & \uv & \uv & \uv\\
         \uv & \uv & \uv & \uv \\
         \tv & \bv & \uv & \tv\\
        \bottomrule
    \end{tabular}
    \quad
    \begin{tabular}{@{}c|ccc@{}}
        \toprule
         $\to_\mathsf{F}$ & \bv & \uv & \tv\\
        \midrule
         \bv & \uv & \uv & \uv\\
         \uv & \bv & \uv & \uv \\
         \tv & \bv & \uv & \tv\\
        \bottomrule
    \end{tabular}
\caption{Three-valued connectives.}
\label{fig:truth-tables2}
\end{figure}

These logics are instances of the more general notion of logic usually studied in algebraic logic (see, e.g., \cite{BP89,F16}). Such notion is commonly taken to include the condition of \emph{structurality}: in case we have a valid inference $\Gamma \vdash \varphi$, we immediately obtain $\sigma(\Gamma) \vdash \sigma(\varphi)$, for any substitution $\sigma$. However, Cooper's original proposal was defined as induced by the matrix above but restricting the evaluation of atomic formulas to the classical values $\bv$ and $\tv$ (see, e.g., \cite{Cooper1968,egre20211,Riv25}); the resulting valuations have been called \emph{Cooper's evaluations} in \cite{egre20211,egreprob}. The idea behind this rationale is that the truth-value $\top$ codifying semantic gaps should enter the picture exclusively by the application of, say, conditional statements in which the antecedent is false. As a consequence, full structurality fails in OL. 

This seems to be also consistent with our remaining logics. For example, against Reichenbach, De Finetti defends that the extra truth-value $\top$ only belongs to propositions \emph{subjectively}, that a proposition is objectively either true or false (see \cite[\S7,8]{deFin}). In a similar fashion, Farrell's intended interpretation of $\top$ as \emph{being inappropriate} explicitly implies `that serious discussion should eschew consideration of atomic propositions which are known to be inappropriate, and hence [$\top$] does not figure into the combinations of values for the atomic propositions' (see \cite[\S1]{Fa79}). In general, the philosophical analysis of indicative conditionals, be it or not through trivalent semantics, has traditionally distinguished the problem of providing an account of indicative conditionals of atomic propositions from that of \emph{nested} conditionals; both tasks seem to be generally taken as radically different in nature (see, e.g., \cite{cooperLL}). 

\section{Technical preliminaries}

Let us present all the notions from \cite{nakov} that we will use later on. We will assume some familiarity with the standard setting of algebraizable logics. For all the unexplained notions or more details see, e.g., \cite{BP89,F16,BuSa00,nakov}. As a matter of convenience, we will use different names for some concepts from \cite{nakov}.

\subsection{Weak logics}

Given an algebraic language $\mathcal{L}$, we will denote the set of atomic formulas by $\mathrm{Var}$ and the term-algebra by $\mathrm{Fm}_\mathcal{L}$, dropping the reference to the language when the context is clear. An \emph{atomic substitution} is a substitution sending atomic formulas to atomic formulas (see \cite[Def.2.1]{nakov}). A \emph{weak logic} is a finitary standard logic in which the structurality condition is required to hold only for atomic substitutions (see \cite[Defs.1.2.,2.2]{nakov})\footnote{Note that, since our target logics are all finitary by definition, we do not have to explicitly deal with the restriction to the finitary case.}. In general, a given substitution $\sigma$ will be \emph{admissible} for a weak logic $\vdash$ if $\Gamma \vdash \varphi$ implies that $\sigma[\Gamma] \vdash \sigma(\varphi)$; by definition, all atomic substitutions are admissible (see \cite[Def.2.6]{nakov}). Alternatively, given a weak logic $\vdash$ one can look at the terms $\psi$ such that $\Gamma \vdash \varphi$ implies that $\Gamma[x/\psi] \vdash \varphi[x/\psi]$; the set of all these is called the \emph{core} of $\vdash$ and, by definition, it contains $\mathrm{Var}$ (see \cite[Def.2.8]{nakov}). 

Since we are concerned with matrix-induced logics, it seems natural to ask how these can be generalized in the setting of weak logics. By \emph{expanded algebra} we will understand a structure $(\*A, C)$ formed by an algebra $\*A$ and a unary predicate symbol $C$; the interpretation of $C$ will be called the \emph{core} of the expanded algebra and we will denote it by $core(\*A)$ (see \cite[Def.2.10]{nakov}). The usual model-theoretic definitions apply to this case (see \cite[Def.1.8]{nakov}): given two expanded algebras $(\*{A}, C)$ and $(\*{B}, C)$, a \emph{homomorphism} $h: (\*{A}, C) \to (\*{B}, C)$ is an algebraic homomorphism $h: \*A \to \*B$ such that $h(core(\*A))\subseteq core(B)$; such homomorphism is an \emph{embedding} if it is injective and $h(a)\in core(\*B)$ implies $a \in core(\*A)$; $(\*{A}, C)$ is a \emph{substructure} of $(\*{B}, C)$ if the identity map $id: A \to B$ is an embedding; finally, when $(\*{A}, C)$ and $(\*{B}, C)$ are embeddable into each other we will say that they are \emph{isomorphic}. In a similar way, one can define the usual class-operators $\*S, \*H, \*I$ and $\*P$ (see \cite[1.10]{nakov})\footnote{Here we have to observe that, in \cite{nakov}, $\*H$ is taken to mean the closure under \emph{strong} homomorphisms, that is, those verifying that $h[core(\*A)] = core(\*B)$. On the reasons for this choice, see \cite[Rmk.1.9]{nakov}.} and, consequently, the \emph{(expanded) variety} and \emph{quasivariety} generated by a class of structures $\*K$, denoted, respectively, by $\*V(\*K)$ and $\*Q(\*K)$ (see \cite[Def.1.11]{nakov}). 

Let us see how we can define the weak counterpart of matrix-induced logics. The \emph{expanded term-algebra} has algebraic reduct $\mathrm{Fm}_\mathcal{L}$ and $core(\mathrm{Fm}_\mathcal{L}) := \mathrm{Var}$; hence, an $(\*{A}, C)$-\emph{valuation} is an $\*A$-valuation $h: \mathrm{Fm}_\mathcal{L} \to \*A$ such that $h(\mathrm{Var})\subseteq core(\*A)$ (see \cite[Def.2.15]{nakov}). By \emph{expanded matrix} we will simply understand a tuple $(\*{A}, C, F)$, where $(\*{A}, C)$ is an expanded algebra and $F \subseteq A$ (see \cite[Def.6.4]{nakov}). Given a class $\*K$ of similar expanded matrices, we define the \emph{consequence $\vdash$ induced by $\*K$} as follows: $\Gamma \vdash \varphi$ if and only if for every $(\*{A}, C, F) \in \*K$ and every $(\*{A}, C)$-valuation $h$ it holds that $h[\Gamma]\subseteq F$ implies $h(\varphi) \in F$ (see \cite[Def.6.6]{nakov}). It is proven in \cite[Prop.6.8]{nakov} that the finitary companion of the consequence relation induced by a class of expanded matrices is a weak logic. 

Finally, given a weak logic $\vdash$, we can recover the largest standard logic contained in it; we will call the \emph{schematic fragment} of $\vdash$ the standard logic $\vdash_s$ defined by: $\Gamma \vdash_s \varphi$ if and only if, for every substitution $\sigma$, $\sigma[\Gamma] \vdash \sigma(\varphi)$ (see \cite[Def.4.1]{nakov}). Given a set $X$ of formulas, denote by $\mathrm{At}[X]$ its closure under atomic substitutions; we will say that a weak logic $\vdash$ is \emph{(resp. finitely) representable} if there is (resp. finite) a set of formulas in one variable $\Sigma(x)$ such that $\Gamma \vdash \varphi$ if and only if $\Gamma \cup \mathrm{At}[\Sigma(x)] \vdash_s \varphi$ (see \cite[Def.4.3]{nakov}).

\subsection{Weak algebraizability}

Recall that a standard logic $\vdash$ is \emph{algebraizable} in case there is a tuple $(\*Q, \tau, \Delta)$, where $\*Q$ is a quasivariety and $\tau, \Delta$ are \emph{structural transformers}, i.e. substitution-commuting maps from formulas to equations and from equations to formulas, respectively (see, e.g., \cite[Def.3.1]{nakov}), verifying: (i) $\Gamma \vdash \varphi$ iff $\tau(\Gamma) \vdash_\*Q \tau(\varphi)$ and (ii) $e \dashv\vdash_\*Q \tau[\Delta(e)]$,  where $\vdash_\*Q$ is the equational consequence of $\*Q$ (see, e.g., \cite[Def.3.2; 3.4]{nakov}). Let us briefly introduce the three counterparts for standard algebraizability presented in \cite{nakov}. In what follows, we will denote equations by $e, f, \dots$ and their corresponding components (seen as pairs of terms) as $e_0, e_1, f_0, f_1$ and so on.

To begin with, we need to define the equational consequence relation in this context. Given a class $\*K$ of expanded $\mathcal{L}$-algebras and $E \cup \{e\}$ a set of $\mathcal{L}$-equations, the \emph{equational consequence of $\*K$} is defined as: $E \vdash_\*K e$ if and only if for every $(\*{A}, C)\in \*K$ and every $(\*{A}, C)$-valuation $h$, if $h(f_0) = h(f_1)$ for every $f \in E$ then $h(e_0) = h(e_1)$ (see \cite[Def.2.17]{nakov}). We will also need to restrict ourselves to a special kind of expanded algebras: an expanded algebra $(\*{A}, C)$ is said to be \emph{core-generated} if $\*A$ is spanned by $core(\*A)$. Given a class $\*K$ of expanded algebras, denote by $\*K_{CG}$ the family of its core-generated elements; if $\*K$ is a variety (resp. a quasivariety) then it is said to be \emph{core-generated} if $\*K = \*V(\*K_{CG})$ (resp. if $\*K = \*Q(\*K_{CG})$) (see \cite[Def.2.19]{nakov}). We can then define (see \cite[Def.3.6]{nakov}): 
\begin{definition}
    A weak logic $\vdash$ is \emph{loosely algebraizable} if there is a core-generated expanded quasivariety $\*Q$ and structural transformers $\tau, \Delta$ such that 
    \begin{enumerate}
        \item $\Gamma \vdash \varphi \text{ if and only if } \tau(\Gamma) \vdash_\*Q \tau(\varphi)$,
        \item $\Delta(E) \vdash \Delta(e) \text{ if and only if } E \vdash_\*Q e$,
        \item $\varphi \dashv \vdash \Delta(\tau(\varphi))$,
        \item $e \dashv \vdash_\*Q \tau(\Delta(e))$.
    \end{enumerate}
In such case, we say that $\vdash$ is \emph{loosely algebraized} by $(\*Q, \tau, \Delta)$. 
\end{definition}

Loose algebraizability enjoys the usual uniqueness properties (see \cite[Thm.3.7]{nakov}) and, in order to establish it, it is enough to do so with either conditions (1) and (4) or (2) and (3) (see \cite[Prop.3.8]{nakov}). The second generalized concept of algebraizability is the following (see \cite[3.16]{nakov}): 
\begin{definition}
    A weak logic $\vdash$ is \emph{strictly algebraizable} if it is loosely algebraizable by $(\*Q, \tau, \Delta)$ and, moreover, there is a finite set $\Sigma(x)$ of equations in one variable such that, for every $(\*{A}, C) \in \*Q$, it holds that $core(\*A) = \Sigma[A]$, where $\Sigma[A]$ is the set of all the $a \in A$ such that $e_0(a) = e_1(a)$, for every $e(x) \in \Sigma(x)$. In such case, we say that $\vdash$ is \emph{strictly algebraized} by $(\*Q, \tau, \Delta, \Sigma(x))$.
\end{definition}

Both loose and strict algebraizability satisfy the usual uniqueness theorem (see \cite[Thms.3.7,3.17]{nakov}). The last definition of weak algebraizability that we will present is far more restrictive than the previous ones. Given a quasivariety of expanded $\mathcal{L}$-algebras $\*Q$, any unary $\mathcal{L}$-term in one variable $\delta(x)$ is called a \emph{selector term for $\*Q$} if $\vdash_\*Q \delta(x) \approx \delta^2(x)$ (see \cite[3.20]{nakov}). Then, define (see \cite[Def.3.22]{nakov}): 

\begin{definition}
    A weak logic $\vdash$ is \emph{fixpoint algebraizable} if it is strictly algebraized by $(\*Q, \tau, \Delta, \Sigma(x))$ and, moreover, $\Sigma(x) = \{x \approx \delta(x)\}$ for some selector term $\delta(x)$. 
\end{definition}

\section{Weak logics of indicative conditionals}

\subsection{Generalizing the original logics}

Recall that our intuitions behind the introduction of weak logics had to do with the fact that we wanted to restrict the domain to which atomic formulas are mapped, namely, the classical truth-values. Hence, for the algebras $\*{DF_3}$, $\*{OL_3}$, $\*{F_3}$, $\*{CN_3}$, their core should be $C:=\{\bv, \tv\}$. Thus, define:
\begin{enumerate}
    \item $\mathrm{wDF}$ as the weak logic induced by the expanded matrix $(\mathbf{DF_3}, C, D)$;
    \item $\mathrm{OL}$ as the weak logic induced by the expanded matrix $(\mathbf{OL_3}, C, D)$;
    \item $\mathrm{wF}$ as the weak logic induced by the expanded matrix $(\mathbf{F_3}, C, D)$;
    \item $\mathrm{wCN}$ as the weak logic induced by the expanded matrix $(\mathbf{CN_3}, C, D)$.
\end{enumerate}

It is immediate, by inspection of the table in Fig. \ref{fig:truth-tables2}, that the expanded algebras with algebraic reducts $\*{DF_3}$, $\*{OL_3}$, $\*{F_3}$, $\*{CN_3}$ and core $C$ are core-generated, for this amounts to being able to obtain $\top$ by means of $\bv$ and $\tv$ and the corresponding connectives. It is natural to ask for the exact relationship between the original standard logics and their weak counterparts. We can start by proving the following: 
\begin{lemma}
    Let $\vdash \in \{\mathrm{wDF, OL, wF, wCN}\}$ and denote by $(\*{A}, C, D)$ its generating expanded matrix. Then, given an $\*{A}$-valuation $v$, there is an $(\*{A}, C)$-valuation $h$ and a substitution $\sigma$ such that $v = h \circ \sigma$.
\end{lemma}
\begin{proof}
    This is an instance of \cite[Lem.2.20]{nakov}, which holds because each $(\*{A}, C)$ is core-generated.
\end{proof}

\begin{theorem}
    The schematic fragments of $\mathrm{wDF}$, $\mathrm{OL}$, $\mathrm{wF}$ and $\mathrm{wCN}$ are, respectively, $\mathrm{DF}$, $\mathrm{sOL}$, $\mathrm{F}$ and $\mathrm{CN}$. 
\end{theorem}
\begin{proof}
    Let us denote $\vdash \in \{\mathrm{wDF, OL, wF, wCN}\}$ and the corresponding standard logic by $\vdash' \in \{\mathrm{DF, sOL, F, CN}\}$. Denote the expanded matrix $(\*{A}, C, D)$. 

    Let us check that $\vdash' \subseteq \vdash$. Note that, if $\Gamma \vdash' \varphi$, we then have that for every $\*A$-valuation $v$ it holds that $v[\Gamma]\subseteq D$ implies that $v(\varphi) \in D$. Then, $\Gamma \vdash \varphi$ holds if and only if for every $(\*{A}, C)$-valuation $h$ it holds that $h[\Gamma] \subseteq D$ implies $h(\varphi) \in D$. However, note that every $(\*{A}, C)$-valuation is, by definition, an $\*A$-valuation, so the result follows. Now, since $\vdash_s$ is, by definition, the largest structural logic contained in $\vdash$, we get that $\vdash' \subseteq \vdash_s$.
    
    On the other hand, let us see that $\vdash_s \subseteq \vdash'$. Given an inference $\Gamma \vdash_s \varphi$, this means that, for every substitution $\sigma$, it holds that $\sigma(\Gamma) \vdash \sigma(\varphi)$. This, in turn, means that, for every $(\*{A}, C)$-valuation $h$ and every substitution $\sigma$, $h(\sigma(\Gamma))\subseteq D$ implies that $h(\sigma(\varphi))\in D$. Now, we want to see that $\Gamma \vdash' \varphi$. Let $v$ be an arbitrary $\*A$-valuation such that $v(\Gamma) \subseteq D$. By the Lemma above, there are an $(\*{A}, C)$-valuation $h$ and a substitution $\sigma$ with $v = h \circ \sigma$. Hence, we have that $v(\Gamma) = h(\sigma(\Gamma))\subseteq D$. By the preceding assumption, we deduce that $h(\sigma(\varphi)) = v(\varphi) \in D$, as desired. 
    
    Hence, we have seen that $\vdash_s = \vdash'$. 
\end{proof}

From here, we can already deduce the following negative result: 

\begin{corollary}
    $\mathrm{wDF}$ is not loosely algebraizable. Hence, it is neither strictly nor fixpoint algebraizable.
\end{corollary}
\begin{proof}
     It is known \cite[Prop.4.4]{nakov} that if a weak logic $\vdash$ is loosely algebraized by $(\*Q, \tau, \Delta)$ then $\vdash_s$ is algebraized by $(\*Q\restriction \mathcal{L}, \tau, \Delta)$, where the elements of $\*Q\restriction \mathcal{L}$ are the algebraic reducts of those of $\*Q$. Hence, if wDF were loosely algebraizable, $\mathrm{wDF}_s$ would be algebraizable. However, since the previous Theorem tells us that $\mathrm{wDF}_s = \mathrm{DF}$, this would imply that DF is algebraizable, which we know that cannot be the case (see above and \cite[Prop.1]{wollic}).
\end{proof}

It then remains to see what happens with the weak logics whose schematic fragment is algebraizable. 

\subsection{Core-definability}

It seems sensible to first attack strict algebraizability since, in case we obtained a positive result for our remaining logics, we would get loose algebraizability for free. Our strategy will consist in using \cite[Cor.4.6]{nakov}, which tells us that an $\mathcal{L}$-weak logic $\vdash$ is strictly algebraized by $(\*Q, \Sigma, \tau, \Delta)$ if and only if $\vdash_s$ is algebraized by $(\*Q \restriction \mathcal{L}, \Delta, \tau)$ and $\vdash$ is representable by $\Delta(\Sigma)$. Since we know that sOL, F and CN are algebraizable with respect to the classes of OL, F and CN-algebras, respectively (see above and \cite{Riv25,wollic}), these are the candidates for $\*Q \restriction \mathcal{L}$. However, these classes contain, in each case, the algebraic reduct of the corresponding generating matrix, i.e., $\mathbf{OL_3}, \mathbf{F_3}$ and $\mathbf{CN_3}$. The next observation shows that these algebras do not admit a definable core as required by strict algebraizability and that, as a consequence, the corresponding quasivarieties cannot be witnesses of such property:  

\begin{lemma}
    Let $\vdash \in \{\mathrm{wDF, OL, wF, wCN}\}$ and denote each corresponding generating matrix by $(\*A, C, D)$. Then, $C$ is not definable in $\*A$ by any finite set of equations in one variable. 
\end{lemma}
\begin{proof}
    Otherwise, we would be able to find such a set $\Sigma(x)$ with only solutions $\bv$ and $\tv$. However, by structural induction plus checking the tables of the connectives one can see that every unary term $t(x)$ in the original signature $(\neg, \land, \lor, \to)$ verifies that $t(\top) = \top$ (indeed, the basic terms $\neg x$, $x \to x$, $x \land x$ and $x \lor x$ all yield $\top$ when evaluated in $\top$; the remaining cases follow easily from the induction hypothesis). Hence, for every $e(x)\in \Sigma(x)$ we would have that $e_0(\top) = \top = e_1(\top)$, so that $\top$ would also be a solution of $\Sigma(x)$, which is impossible. 
\end{proof}

Note that the preceding reasoning applies to selector terms as well.

\begin{theorem}
    $\mathrm{OL}$, $\mathrm{wF}$ and $\mathrm{wCN}$ fail to be strictly algebraizable and, as a consequence, fixpoint algebraizable. 
\end{theorem}
\begin{proof}
    Let us prove this for OL, the remaining cases are analogous. Suppose that OL is strictly algebraized by $(\*Q, \Sigma(x), \tau, \Delta)$. Then, in particular, we know that $(\*Q \restriction \mathcal{L}, \tau, \Delta)$ is an algebraization of $\mathrm{OL}_s$, which coincides with $\mathrm{sOL}$ by the last Theorem. By the uniqueness of the algebraization of sOL (see, e.g., \cite[3.5]{nakov}), we must have that $\*Q \restriction \mathcal{L}$ is the class of OL-algebras, which includes $\mathbf{OL_3}$. Hence, $\*Q$ contains, in particular, the expanded algebra $(\mathbf{OL_3}, C)$. By assumption, we obtain that $C$ must be definable in $\mathbf{OL_3}$ by $\Sigma(x)$, which contradicts the preceding Lemma. Therefore, OL cannot be strictly algebraizable.
\end{proof}

%{\color{red}
Hence, we cannot hope to obtain the loose algebraizability of OL, wF and wCN for free. However, we can still prove it straightforwardly: 

\begin{proposition}
    $\mathrm{OL}$, $\mathrm{wF}$ and $\mathrm{wCN}$ are loosely algebraizable. 
\end{proposition}
\begin{proof}
    Let us check the case of $\vdash:=\mathrm{OL}$, since the others are similar. Consider the same transformers $\tau, \Delta$ as in the standard case (see above). Define $\*Q := Q(\*{OL_3}, C, D)$. Then, since $(\*{OL_3}, C, D)$ is core-generated, we have that $\*Q$ is core-generated\footnote{This is a general fact: note that $\*Q = Q(\*{OL_3}, C, D) \subseteq Q(\*Q_{CG})\subseteq \*Q$.}. On the other hand, note that $\vdash_{\{(\*{OL_3}, C, D)\}} = \vdash_\*Q$ is clear by definition. It only remains to check loose algebraizability and, moreover, it is enough to check conditions (1) and (4) above. The proof is essentially that of \cite[Thm.6]{wollic} taking under account that we are now dealing with $(\*{OL_3}, C)$-valuations. Therefore, OL is loosely algebraizable with respect to $(\*Q, \tau, \Delta)$. 
    
\end{proof}
%}

\subsection{Expanding the language}

The failure of strict algebraizability seems to indicate that we should change the language: indeed, if we add the constant $\tv$ to the original signature $(\neg, \land, \lor, \to)$, the set of equations $\Sigma(x) := \{x \lor \neg x \approx \tv\}$ defines the core for the preceding three-element algebras\footnote{Note that, in general, equational definability of the core can be obtained by appropriately expanding the language. Given an algebra $\*A$ and a given element $b \in A$, we can expand its signature with the unary operation $f$ sending each $a$ to itself if $a \in core(A)$ and to $b$ otherwise, so that $\{x \approx f(x)\}$ defines $core(A)$. Despite this, one would still need to see what happens with algebraizability issues. Moreover, here we will expand the language minimally, i.e. by only adding a constant symbol.}. Hence, it seems natural to define: 
\begin{enumerate}
    \item $\mathrm{sOL}^\tv$, the logic induced by $(\mathbf{OL_3}^\tv, D)$, where $\mathbf{OL_3}^\tv := (A_3; \tv, \neg, \land_\mathsf{OL}, \lor_\mathsf{OL}, \newline \to_\mathsf{OL})$;
    \item $\mathrm{F}^\tv$, the logic induced by $(\mathbf{F_3}^\tv, D)$, where $\mathbf{F_3}^\tv := (A_3; \tv, \neg, \land_\mathsf{K}, \lor_\mathsf{K}, \to_\mathsf{F})$;
    \item$\mathrm{CN}^\tv$, the logic induced by $(\mathbf{CN_3}^\tv, D)$, where $\mathbf{CN_3}^\tv := (A_3; \tv, \neg, \land_\mathsf{K}, \lor_\mathsf{K}, \to_\mathsf{OL})$;
\end{enumerate}
and, letting again $C := \{\bv, \tv\}$:
\begin{enumerate}
    \item $\mathrm{OL}^\tv$, the weak logic induced by the expanded matrix $(\mathbf{OL_3}^\tv, C, D)$;
    \item $\mathrm{wF}^\tv$, the weak logic induced by the expanded matrix $(\mathbf{F_3}^\tv, C, D)$;
    \item$\mathrm{wCN}^\tv$, the weak logic induced by the expanded matrix $(\mathbf{CN_3}^\tv, C, D)$.
\end{enumerate}

Now, the general idea is the following. First, we have to check that each standard logic expanded with $\tv$ is algebraizable relative to some tuple $(\*Q, \tau, \Delta)$. Then, we need to prove that each of these logics coincides with the schematic fragment of the corresponding weak ones. With this, \cite[Prop.3.12]{nakov} tells us that, taking $\*Q$ and $\Sigma(x) := \{x \lor \neg x \approx \tv\}$, the class $\{(\*A, \Sigma[A]) \, | \, \*A \in \*Q\}$ is an expanded quasivariety. Once we also had the core-definability of such quasivariety, it would remain to check that the corresponding weak logic is representable by $\Delta[\Sigma(x)]$; this, by \cite[Cor.4.6]{nakov}, would imply the strict algebraizability of such logic. 

%However, note that we do not know the behavior of the core-generated elements of such variety. Note that if we had that $(\*Q, \tau, \Delta)$ is a witness of the algebraizability of the standard logic, we could define $\*K := \{(\*A, \Sigma[A]) \, | \, \*A \in \*Q\}$ and $\*Q' := \*Q(\*K_{CG})$. Observe that $\*Q'$ would be a core-generated quasivariety because $\*K_{CG} \subseteq \*Q'_{CG} \subseteq \*Q'$, so $\*Q' = \*Q(\*K_{CG}) \subseteq \*Q(\*Q'_{CG})\subseteq \*Q(\*Q') = \*Q'$. Alternatively, we could try to see that the resulting quasivariety is generated by a core-generated element, which would immediately prove that it is core-generated. 
%Our strategy here will be to go through twist representations of the elements of $\*Q$; consequently, we will make use of already known results for sOL, F and CN (see \cite{Riv25,wollic,ebl}). This is because we also wish to manually check what happens with the definable core when we pick general twist structures. 

Let us see what happens in each case separately. 

\subsubsection{Cooper.} Let us restrict ourselves to the case of $\mathrm{sOL}^\tv$. We can prove the following result in a similar way as \cite[Thm.6]{wollic}:
\begin{lemma}
    $\mathrm{sOL}^\tv$ is algebraizable with respect to $(\*Q(\mathbf{OL_3}^\tv), \tau, \Delta)$, where
    $$\tau: x \mapsto x \approx x \to x,$$
    $$\Delta: e \mapsto \{e_0 \to e_1, e_1 \to e_0, \neg e_0 \to\neg e_1, \neg e_1 \to \neg e_0\}.$$
\end{lemma}
\begin{proof}
    Since the witnessing quasivariety is $\*Q(\mathbf{OL_3}^\tv)$ and $\vDash_{\*Q(\mathbf{OL_3}^\tv)} = \vDash_{\{\mathbf{OL_3}^\tv\}}$, we only need to check that happens with the conditions (i) and (ii) of standard algebraizability in the three-element case, which are easy computations.
\end{proof}

Note that $(\mathbf{OL_3}^\tv, C)$ is core-generated; this allows us to prove the following proposition as we did before: 

\begin{lemma}
    The schematic fragment of $\mathrm{OL}^\tv$ is precisely $\mathrm{sOL}^\tv$.
\end{lemma}

Now, we wish to prove that the quasivariety 
$$\*{OL}^\tv:= \{(\*A, \Sigma[A]) \, | \, \*A \in \*Q(\mathbf{OL_3}^\tv)\},$$ where $\Sigma(x) := \{x \lor \neg x \approx \tv\}$, is core-generated. It turns out that: 

\begin{lemma}
    $\*{OL}^\tv = \*Q(\mathbf{OL_3}^\tv, C)$. Therefore, $\*{OL}^\tv$ is generated by a core-generated element, hence core-generated. 
\end{lemma}
\begin{proof}
    Clearly, $\*Q(\mathbf{OL_3}^\tv, \{\bv, \tv\}) \subseteq \*{OL}^\tv$. On the other hand, given $(\*A, \Sigma[A])\in \*{OL}^\tv$, we know that $\*A \in \*Q(\*{OL_3}^\tv) = \*{ISPP}_U(\*{OL_3}^\tv)$. We have to show that $(\*A, \Sigma[A]) \in \*{ISPP}_U(\*{OL_3}^\tv, C)$. In order to do so, it is enough to check that $\Sigma(x)$ commutes with $\*I$, $\*S$, $\*P$ and $\*P_U$, which is clear since equations have this property in general. 
    %{\color{red} Let us see it for $\*S$. We have to see that $\{(\*A, \Sigma[A]) \, | \, \*A \in \*S((\*OL_3^\tv, C))\} = \*S\{(\*OL_3^\tv, C)\}$. For ($\subseteq$), let $(\*A, \Sigma[A])$ such that $\*A \leqslant \*OL_3^\tv$, then note that $a \in \Sigma[A]$ iff $\*A \vDash \Sigma(a)$ iff $\*OL_3^\tv \vDash \Sigma(a)$ iff $a \in C$. For $(\supseteq)$, let $(\*A, C)\leqslant (\*OL_3^\tv, C)$. Then, in particular, $\*A \leqslant \*OL_3^\tv$ and $a \in core(\*A)$ iff $a \in core(\*OL_3^\tv)$ iff $\*OL_3^\tv \vDash \Sigma(a)$ iff $\*A \vDash \Sigma(a)$.}
\end{proof}

Now we are in conditions of checking whether strict algebraizability holds: 
\begin{theorem}
    The weak logic $\mathrm{OL}^\tv$ is strictly algebraized by $(\*{OL}^\tv, \Sigma(x), \tau, \Delta)$, where $\Sigma(x) := \{x \lor \neg x \approx \tv\}$. In consequence, $\mathrm{OL}^\tv$ is loosely algebraizable.
\end{theorem}
\begin{proof}
    We have seen before that $\mathrm{sOL}^\tv$ is algebraized by $(\*Q(\mathbf{OL_3}^\tv), \tau, \Delta)$. Note that, indeed, $\*{OL}^\tv \restriction \mathcal{L} = \*Q(\mathbf{OL_3}^\tv$). Hence, it is enough to check that it is representable by $\Delta(\{x \lor \neg x \approx \tv\})$ by \cite[Cor.4.6]{nakov}. Observe that
    $$\Delta(\{x \lor \neg x \approx \tv\}) =  \{x \lor \neg x \to \tv, \neg (x \lor \neg x) \to \neg\tv, \tv \to x \lor \neg x, \neg \tv \to \neg (x \lor \neg x)\}.$$
    Denote $E := \mathrm{At}(\Delta(\Sigma(x)))$, $\vdash := \mathrm{OL}^\tv$ and $\vdash_s := \mathrm{sOL}^\tv$. We have to see that: 
    $$\Gamma \vdash \varphi \text{ iff } \Gamma \cup E \vdash_s \varphi.$$
    
    ($\leftarrow$) If $\Gamma \cup E \vdash_s \varphi$ then, for every $\*{OL_3}^\tv$-valuation $h$ it will hold that $h(\Gamma \cup E) \subseteq D$ implies that $h(\varphi) \in D$. Given an arbitrary $(\*{OL_3}^\tv, C)$-valuation $g$ such that $g(\Gamma) \subseteq D$, note that $g(E) \subseteq D$ by computation (since we only have the cases $\tv \leftrightarrow \tv$ or $\bv \leftrightarrow \bv$, for $x$ can only receive values $\bv, \tv$), so $g(\Gamma \cup E) \subseteq g(\Gamma) \cup g(E) \subseteq D$. Since, in particular, $g$ is an $\*{OL_3}^\tv$ valuation, it holds that $g(\varphi) \in D$ by assumption. 
    
    ($\rightarrow$) If $\Gamma \vdash \varphi$, this means that for every $(\*{OL_3}^\tv, C)$-valuation $h$ it holds that $h(\Gamma) \subseteq D$ implies $h(\varphi)\in D$. Now, let $g$ be an arbitrary $\*{OL_3}^\tv$-valuation such that $g(\Gamma \cup E)\subseteq D$. In particular, $g(\Gamma) \subseteq D$. Let us see that $g$ is an $(\*{OL_3}^\tv, C)$-valuation. Suppose otherwise. Then, there is an atomic formula $p$ such that $g(p) = \top$. Hence, since $g(\Delta(\{p \lor \neg p \approx \tv\})) \subseteq E$ (we have applied the atomic substitution $\sigma: x \mapsto p$), we must have that $g(\Delta(\{p \lor \neg p \approx \tv\})) \subseteq D$. However, note that $g(p \lor \neg p) = \top$, so we have that $\top \to \bv = \bv \in D$, which is impossible. Hence, $g$ is an $(\*{OL_3}^\tv, C)$-valuation such that $g(\Gamma)\subseteq D$ and, by assumption, $g(\varphi) \in D$.  
\end{proof}

\subsubsection{Farrell.} Since CN is essentially connected to F (see \cite[Thm.8]{wollic}), we restrict ourselves to the latter. We begin by checking that the corresponding standard logic is algebraizable:

\begin{lemma}
    $\mathrm{F}^\tv$ is algebraizable with respect to $(\*Q(\mathbf{F_3}^\tv), \tau, \Delta)$, where
    $$\tau: x \mapsto x \approx x \to x,$$
    $$\Delta: e \mapsto \{e_0 \to e_1, e_1 \to e_0, \neg e_0 \to\neg e_1, \neg e_1 \to \neg e_0\}.$$
\end{lemma}

And that it coincides with the schematic fragment of the weak logic (note that $(\mathbf{F_3}, C)$ is core-generated): 

\begin{lemma}
    The schematic fragment of $\mathrm{wF}^\tv$ is precisely $\mathrm{F}^\tv$.
\end{lemma}

Now, as before, we want to check that the expanded quasivariety 
$$\*{F}^\tv:= \{(\*A, \Sigma[A]) \, |  \, \*A \in \*Q(\mathbf{F_3}^\tv)\},$$ where $\Sigma(x) := \{x \lor \neg x \approx \tv\}$, is core-generated. As before, it is enough to see that: 

\begin{lemma}
     $\*{F}^\tv = \*Q(\mathbf{F_3}^\tv, C)$. Therefore, $\*{F}^\tv$ is generated by a core-generated element, hence core-generated. 
\end{lemma}

It remains to observe that the proof of the last theorem works for this case as well, since $\top \to_\mathsf{F} \bv = \bv$: 

\begin{theorem}
    The weak logic $\mathrm{F}^\tv$ is strictly algebraized by $(\*{F}^\tv, \Sigma(x), \tau, \Delta)$, where $\Sigma(x) := \{x \lor \neg x \approx \tv\}$. In consequence, $\mathrm{F}^\tv$ is loosely algebraizable.
\end{theorem}

\subsection{Twist-representations}

It is natural to ask how the expansion of the language interacts with the twist-representations of OL, F and CN-algebras provided in \cite{Riv25,wollic,ebl}. In particular, we wish to relate core-definability with some basic definability property of twist-algebras. 

As before, we proceed with each case separately.

\subsubsection{Cooper.} The candidate of twist-construction for $\mathrm{sOL}^\tv$ looks as follows (cf. \cite[Def.7]{ebl}): 

\begin{definition}
Let $\*B := (B; 0, 1, \neg, \land, \to)$ be a Boolean algebra. The \emph{full $\mathrm{sOL}^\tv$-twist-algebra over $\*B$} is the algebra $\mathbf{B}^{\bowtie}$ having as universe $\{(a_1, a_2)\in B^2 \, | \, a_1 \to a_2 =a_2\}$ (the condition can be equivalently stated as $a_1 \lor a_2 = 1$) and, as operations:
\begin{itemize}
    \setlength \itemsep{0pt}   
    \item[i.] $(x_1, x_2) * (y_1, y_2) := (x_1 \land y_1, (x_1 \to y_2)\land (y_1 \to x_2)),$ 
    \item[ii.] $(x_1, x_2) \to (y_1, y_2) := (x_1 \to y_1, x_1 \to y_2),$ 
    \item[iii.] $\neg (x_1, x_2) := (x_2, x_1)$, 
    \item[iv.] $\tv := (1, 0)$. 
\end{itemize}
The operation $+$ is obtained as the De Morgan dual of $*$, namely, $x + y : = \neg (\neg x * \neg y)$.
\end{definition}

\begin{definition}
    An \emph{$\mathrm{sOL}^\tv$-twist-algebra over} $\*B$ is any subalgebra $\*A \leqslant \*B^{\bowtie}$ such that $\pi_1[A] = B$ (where $\pi_1$ is the projection on the first coordinate). 
\end{definition}

\begin{lemma}
    Every $\mathrm{sOL}^\tv$-twist-algebra over $\*B$ is full.
\end{lemma}
\begin{proof}
    Let $\*A \leqslant \*B^{\bowtie}$ with $\pi_1[A] = B$. Let $(x, y) \in \*B^{\bowtie}$. Let us see that $(x, y)$ belongs to $\*A$. Note that, by definition, we must have that $(x, u) \in \*A$ for some $u \in B$. We then have: 
    $$\neg(x, u) \to (x, u) = (u, x)\to (x, u) = (u \to x, u \to u) = (x, 1) \in \*A.$$
    Similarly, since $\neg(x, y) = (y, x)\in \*B^{\bowtie}$, we also have that $(y, v)\in \*A$ for some $v \in B$ and, as before, $(y, 1) \in \*A$. Then, 
    $$(x, 1) * (1, y) = (x \land 1, (x \to y) \land (1 \to 1)) = (x, (x \to y)) = (x, y) \in \*A,$$
    as desired.
\end{proof}

On the other hand, we need a class of algebras to which $\mathrm{sOL}^\tv$-twist-algebras belong (cf. \cite[Def.6]{ebl}):
\begin{definition}
    An $\mathrm{sOL}^\tv$\emph{-algebra} is an algebra $(A;\tv, \neg, *, \to)$ such that $(A; \neg, *, \to)$ is an OL-algebra and, moreover, satisfies\footnote{Note that this condition can be stated as the two equations $(\tv \to \neg \tv) \land (\neg x \to x) \approx \tv \to \neg \tv$ and $(\neg x \to x) \land (\neg \tv \to \tv) \approx \neg x \to x$, respectively.}: 
        $$\tv \to \neg \tv \leqslant \neg x \to x \leqslant \neg \tv \to \tv,$$
        for every $x\in A$.
\end{definition}

The idea now is to generalize the results from \cite[\S2.1]{ebl} for the case of sOL:
\begin{lemma}
    Given a $\mathrm{sOL}^\tv$-algebra $\*A$, define $\Diamond x := \neg x \to x$. Then, $\Diamond(\*A) :=(\Diamond[A];  \tv \to \neg \tv , \neg \tv \to \tv, \neg, \land, \to)$ is a Boolean algebra.  
\end{lemma}
\begin{proof}
    We already know that $(\Diamond[A]; \land, \to)$ is a generalized Boolean algebra (see \cite[\S2.1]{ebl}). Note that, by the definition of $\mathrm{sOL}^\tv$-algebras, $\Diamond x = \neg x \to x \leqslant \neg \tv \to \tv$ and $\tv \to \neg \tv \leqslant \neg x\to x = \Diamond x$. Hence, $(\Diamond[A]; \land, \to)$ is a bounded generalized Boolean algebra, i.e. a Boolean algebra.
\end{proof}

\begin{proposition}
    Every $\mathrm{sOL}^\tv$-twist-algebra is a $\mathrm{sOL}^\tv$-algebra. Conversely, every $\mathrm{sOL}^\tv$-algebra $\*A$ is isomorphic to a $\mathrm{sOL}^\tv$-twist-algebra over $\Diamond(\*A)$ as witnessed by $\iota: \*A \to \Diamond(\*A)\times \Diamond(\*A): a \mapsto (\Diamond a, \Diamond \neg a)$. 
\end{proposition}
\begin{proof}
    In order to see that every $\mathrm{sOL}^\tv$-twist-algebra is a $\mathrm{sOL}^\tv$-algebra one only needs to check that the additional condition from the definition of $\mathrm{sOL}^\tv$-algebras holds, as it is indeed the case. It remains to see that $\iota$ preserves the constant operation $\tv$ (see \cite[Thm.2.5]{Riv25}, \cite[Thm.8]{ebl}): 
    $$\iota(\tv) = (\Diamond \tv, \Diamond \neg \tv) = (\neg\tv \to \tv, \neg \neg \tv \to \neg \tv) = (\neg\tv \to \tv, \tv \to \neg \tv),$$
    where the first and second components are the top and bottom elements of $\Diamond \*A$, respectively. 
\end{proof}

Hence, in particular, every element of $\*Q(\mathbf{OL_3}^\tv)$ is twist-representable in the sense above. We have, in fact:
%\begin{proof}
%    Note that $\mathbf{OL_3}^\tv$ is a $\mathrm{sOL}^\tv$-algebra, so every element of $\*Q(\mathbf{OL_3}^\tv)$ will also be a $\mathrm{sOL}^\tv$-algebra. Hence, by the preceding result, every element of $\*Q(\mathbf{OL_3}^\tv)$ is isomorphic to some $\mathrm{sOL}^\tv$-twist-algebra, as desired. 
%\end{proof}

\begin{proposition}
    Every expanded algebra formed by a $\mathrm{sOL}^\tv$-twist-algebra and the core defined by $\{x \lor \neg x \approx \tv\}$ is core-generated.
\end{proposition}
\begin{proof}
Let us denote the core by $C$. If $(x, y) \in C$ then
$$(x, y) + \neg (x, y) = (x, y) + (y, x) = ((y \to y) \land (x \to x), y\land x) = (1, y \land x) = (1, 0)$$
and this, together with the fact that we assume in general that $x \lor y = 1$\footnote{Indeed, this condition is equivalent to the one imposed in the universe of our algebra.}, gives us that $x$ and $y$ are Boolean complements. Suppose that we have an arbitrary element of our twist-algebra $(x, y)$. We hence can define $(x, -x)$ and $(y, -y)$ as elements in the core, where $-a$ is the Boolean complement of $a$. Then, $(-x, x) = \neg (x, -x) \in \langle C\rangle$ and
$$(-x, x) \to (-x, x) = (-x \to -x, -x \to x) = (1, x)$$
must be in $\langle C\rangle$, as well as $(x, 1) = \neg (1, x)$. But note that
$$(x, 1) * (1, y) = (x \land 1, (x \to y) \land (1 \to 1)) = (x, (x \to y) \land 1) = (x, x \to y) = (x, y),$$
so we also have $(x, y) \in \langle C\rangle$. Thus, $C$ spans the whole universe of our twist-algebra.

\end{proof}
%\begin{corollary}
%    The quasivariety $\*{OL}^\tv:= \{(\*A, \Sigma[A]) \, | \, \*A \in \*Q(\mathbf{OL_3}^\tv)\}$, where $\Sigma(x) := \{x \lor \neg x \approx \tv\}$, is core-generated.
    %\footnote{{\color{red} Note that we could have also tried to prove that $\*{OL}^\tv = \*Q((\*{OL_3}, \{\bv, \tv\}))$, so that $(\*{OL_3}, \{\bv, \tv\}) \in \*{OL}^\tv_{CG}$ gives already that $\*{OL}^\tv = \*Q((\*{OL_3}, \{\bv, \tv\})) \subseteq \*Q(\*{OL}^\tv_{CG}) \subseteq \*{OL}^\tv$ and that $\*{OL}^\tv$ is indeed core-generated. However, we believe that the excursion through twist-algebras is more informative.}}
%\end{corollary}

\subsubsection{Farrell.} 
The twist construction here is the following (cf. \cite[Def.30]{ebl}): 
\begin{definition}
    Consider a Boolean algebra $\*B$. We define the \emph{full $\mathrm{F}^\tv$ twist-algebra over $\*B$} as the algebra $\*B^{\bowtie}$ with universe $\{ (a_1 , a_2) \in B \times B \, | \,  a_1 \lor a_2 = 1 
\}$ and operations
\begin{itemize}
    \setlength \itemsep{0pt}   
    \item[i.] $(x_1, x_2) \land (y_1, y_2) := (x_1 \land y_1, x_2 \lor y_2)$,
    \item[ii.] $\neg(x_1, x_2) := (x_2, x_1)$, 
    \item[iii.] $(x_1, x_2) \to (y_1, y_2) := (x_1 \to y_1, x_2 \lor  y_2)$,
    \item[iv.] $\tv := (1, 0)$.
\end{itemize}
As before, one defines $\lor$ as the De Morgan dual of $\land$ and, moreover, we obtain $\top := \neg \tv \to \tv$. 
\end{definition}

\begin{definition}
    An \emph{$\mathrm{F}^\tv$-twist-algebra over} $\*B$ is any subalgebra $\*A \leqslant \*B^{\bowtie}$ such that $\pi_1[A] = B$. 
\end{definition}

It is known that not every F-twist-algebra is full; the counterexample also works in this case (see \cite[Fact 31]{ebl}). 

On the other hand, the corresponding class of algebras looks as follows (cf. \cite[Def.32]{ebl}):

\begin{definition}
    An \emph{$\mathrm{F}^\tv$-algebra} is an algebra $(A; \tv, \uv, \land, \lor, \to, \neg)$ where $(A; \uv, \land, \lor, \to, \neg)$ is a F-algebra and where it holds that: 
    $$\neg \tv \leqslant x \land \top \leqslant \tv,$$
    for every $x \in A$.
\end{definition}

Defining $\Diamond x := x \land \top$, it follows that $(\Diamond[A]; \top, \land, \to)$ is a bounded generalized Boolean algebra (see \cite[Lem.33]{ebl}). Therefore, we get:

\begin{lemma}
    Given a $\mathrm{F}^\tv$-algebra $\*A$, define $\Diamond x := x \land \top$. Then, $\Diamond(\*A) := \newline (\Diamond[A];  \neg \tv, \top, \neg, \land, \to)$ is a Boolean algebra.  
\end{lemma}

Additionally, by adapting the proof of \cite[Thm.34]{ebl}:

\begin{proposition}
     Every $\mathrm{F}^\tv$-twist-algebra is a $\mathrm{F}^\tv$-algebra. Conversely, every $\mathrm{F}^\tv$-algebra $\*A$ is isomorphic to a $\mathrm{F}^\tv$-twist-algebra over $\Diamond(\*A)$ as witnessed by $\iota: \*A \to \Diamond(\*A)\times \Diamond(\*A): a \mapsto (\Diamond a, \Diamond \neg a)$. 
\end{proposition}
\begin{proof}
    As before, the first claim is a matter of computation. For the second one, we need to check that the map $\iota$ preserves $\tv$: 
    $$\iota(\tv) = (\Diamond \tv, \Diamond \neg \tv) = (\tv \land \top, \neg \tv \land \top) = (\top, \neg \tv),$$
    and these coincide with, respectively, the top and bottom elements of $\Diamond(\*A)$, as desired.
    
\end{proof}

In particular, every element of $\*Q(\mathbf{F_3}^\tv)$ is twist-representable in the sense above.

As before, we are now able to directly check core-definability, with the notable restriction to \emph{full} twist-algebras. The reason for this is that precisely the example of a non-full F-twist-algebra (see above and \cite[Fact 31]{ebl}) indicates that a non-full $\mathrm{F}^\tv$-twist-algebra $\*A$ does not contain, in general, elements of the form $(a, -a)$, where $a \in \pi_1[A]$; in these cases, the following trick does not work anymore:  

\begin{proposition}
    Every expanded algebra formed by a full $\mathrm{F}^\tv$-twist-algebra and the core defined by $\{x \lor \neg x \approx \tv\}$ is core-generated.
\end{proposition}
\begin{proof}
    Let us denote again the core by $C$. Note that, given $(x, y)\in C$, 
    $$(x, y) \lor \neg (x, y) = (x, y) \lor (y, x) = (x\lor y, x \land y) = (1, x \land y) = (1, 0),$$
    so again we have in our core elements of the form $(a, -a)$, where $-a$ is the Boolean complement of $a$. Note that, for every $(a, b) \in \langle C\rangle$ we have that 
    $$(a, b) \to (1, 0) = (a \to 1, b \lor 0) = (1, b) \in \langle C\rangle.$$
    Now, given an arbitrary element $(x, y)$ from our algebra, consider the elements $(x, -x), (-y, y) \in \langle C\rangle$. By the previous observation, we also have that $(1, y) \in \langle C\rangle$. Therefore, 
    $$(x, -x) \land (1, y) = (x \land 1, -x \lor y) = (x, -x \lor y) \in \langle C \rangle.$$
    We only need to check that 
    $$-x \lor y = (-x \lor y) \land 1 = (-x \lor y) \land (x \lor y) = (-x \land x) \lor y = 0 \lor y = y.$$
    Hence, we obtain that $(x, y)\in \langle C \rangle$, as desired.
\end{proof}

\section{Future work}

It would be nice to find a solution for the following problems in the future: 
\begin{enumerate}
\setlength\itemsep{10pt}
%{\color{red}
%    \item \emph{Settling loose algebraizability.} We have seen above that OL, wF and wCN are not strictly algebraizable. However, it is natural to ask if they are at least loosely algebraizable. We could perhaps find inspiration in \cite[\S7.3]{nakov}, but the means described there for establishing loose algebraizability are \emph{ad hoc}.
%}

    \item \emph{Axiomatizability.}  It is known that OL can be axiomatized by taking the axiomatization of sOL and adding the axiom $\vdash (p \land \neg p) \to q$, which holds for the atomic case (see \cite{Greati23}). As happens with DF, F and CN, sOL admits an analytic axiomatization that can be translated into a single-conclusion one (see \cite{tableaux}). However, for the case of OL, a multiple-conclusion axiomatization for OL can be obtained by taking the preceding one of sOL and adding the rules (see \cite[Thm.3]{Greati23}): 
        $$\{ \{p, \neg p\} / \varnothing [p] \, | \, p \in \mathrm{Var}\}.$$
    Similarly, sOL admits a disjunction (in the sense of \cite{Greati23}), so this multiple-conclusion calculus can be converted into a single-conclusion one. Since the disjunction of DF, F and CN is, by definition, also a disjunction of wDF, wF and wCN, it would remain to check how to obtain a multiple-conclusion axiomatization of wDF, wF and wCN: can the preceding observation on OL work for these cases as well?

    \item \emph{Philosophical motivation.} Above, we have argued that considering the weak versions of our logics sits well with the philosophical content intended to be captured by the original logics. Later, we have expanded the language with $\tv$ so, in some sense, the resulting logics are generalizations of the previous ones where one can explicitly talk about truth (and falsity). Is this also consistent with the motivation behind a logic of indicative conditionals?
\end{enumerate}

\vspace{1cm}

\begin{credits}
\subsubsection{\ackname} 
I would like to thank Umberto Rivieccio for providing me with some crucial insights and introducing me to the notion of weak algebraizability in the context of the three-valued logics of indicative conditionals presented in the paper. I also wish to thank the anonymous referees of ReacTS 2026 for their exhaustive comments and suggestions.
\end{credits}

\newpage
\bibliographystyle{splncs04}
\bibliography{bib}
\end{document}